\documentclass[pdflatex,sn-mathphys-num]{sn-jnl}

\usepackage{amsmath,amssymb,amsfonts}
\usepackage{amsthm}
\usepackage{mathrsfs}

\allowdisplaybreaks
\numberwithin{equation}{section}

\theoremstyle{plain}
\newtheorem{theorem}{Theorem}[section]
\newtheorem{lemma}[theorem]{Lemma}
\newtheorem{proposition}[theorem]{Proposition}
\theoremstyle{definition}
\newtheorem{definition}[theorem]{Definition}
\newtheorem{example}[theorem]{Example}

\newcommand{\N}{\mathbb N}
\newcommand{\eps}{\varepsilon}

\title{Variable-window relaxed asymptotic contractions}

\author*[1]{\fnm{Jie} \sur{Shi}}\email{shijie@whu.edu.cn}

\affil*[1]{%
\orgdiv{Department of Mathematics and Statistics},
\orgname{Hubei Engineering University},
\orgaddress{%
\street{272 Traffic Avenue},
\city{Xiaogan},
\postcode{432000},
\state{Hubei},
\country{China}}}

\abstract{We introduce a variable-window framework for relaxed asymptotic
contractions on complete metric spaces.  The framework uses two comparison
quantities defined from a window of variable length, together with a sequence
of moduli that converges locally uniformly to a Boyd--Wong function.  The
window length may depend on the pair of points, and it is required only to be
locally bounded.  We prove that every continuous map in the resulting class
that has a bounded orbit possesses a unique fixed point, and all iterates
converge to it.  The class strictly contains every class obtained by fixing
the window length in advance.  An explicit tree construction shows that this
inclusion is strict at the first level, and the construction is realized in
concrete function-space settings, including classical and non-Archimedean
Banach spaces.}


\begin{document}
\maketitle


\section{Introduction}

The contraction mapping principle of Banach \cite{Banach1922} is one of the
central tools of metric fixed point theory.  For a complete metric space
\((X,d)\), a constant \(\alpha\in[0,1)\), and a self-map \(T:X\to X\), the
condition is
\begin{equation}\label{eq:intro-banach}
d(Tx,Ty)\le \alpha\,d(x,y)\qquad(x,y\in X).
\end{equation}
Banach's theorem asserts that \(T\) has a unique fixed point \(z\), and that
\(T^nx\to z\) for every \(x\in X\).  Two features of \eqref{eq:intro-banach}
are particularly visible: the Lipschitz constant is linear, and the
comparison is made at the initial pair \((x,y)\) in one step.  Much of the
later theory is obtained by weakening one of these two features.

The first line of development replaces the constant \(\alpha\) by a
contractive control function.  Rakotch \cite{Rakotch1962} allowed the
coefficient to depend on the distance and assumed
\begin{equation}\label{eq:intro-rakotch}
d(Tx,Ty)\le \alpha\bigl(d(x,y)\bigr)d(x,y),
\end{equation}
where
\begin{equation}
\alpha:(0,\infty)\to[0,1)
\end{equation}
is nonincreasing; the contraction therefore becomes gradually stronger as
the distance decreases.
Edelstein \cite{Edelstein1962} kept a strict inequality,
\begin{equation}\label{eq:intro-edelstein}
d(Tx,Ty)<d(x,y)\qquad(x\ne y),
\end{equation}
and proved a fixed point theorem on compact metric spaces.  Boyd and Wong
\cite{BoydWong1969} replaced the linear constant by an upper semicontinuous
function
\begin{equation}
\psi:[0,\infty)\to[0,\infty)
\end{equation}
satisfying
\begin{equation}\label{eq:intro-bw}
\psi(0)=0,\qquad \psi(t)<t\quad(t>0),
\end{equation}
and assumed
\begin{equation}\label{eq:intro-bw-condition}
d(Tx,Ty)\le\psi\bigl(d(x,y)\bigr).
\end{equation}
Their theorem yields a unique fixed point on every complete metric space.
Meir and Keeler \cite{MeirKeeler1969} introduced a local form of
contractivity: for every \(\varepsilon>0\) there is \(\delta>0\) such that
\begin{equation}\label{eq:intro-mk}
\varepsilon\le d(x,y)<\varepsilon+\delta
\quad\Longrightarrow\quad
d(Tx,Ty)<\varepsilon.
\end{equation}
This condition is weaker than \eqref{eq:intro-bw-condition}: it avoids a
single global modulus and still forces the Picard iterates to be Cauchy on a
complete metric space.  {\'C}iri{\'c}
\cite{Ciric1974} enlarged the right-hand side to a maximum of five distances,
\begin{equation}\label{eq:intro-ciric}
d(Tx,Ty)\le q\max\{d(x,y),d(x,Tx),d(Ty,y),d(Tx,y),d(Ty,x)\},
\end{equation}
with \(0\le q<1\), and proved the corresponding fixed point theorem.  All
these conditions are one-step conditions: they compare \(Tx\) and \(Ty\) at
the same time, and the right-hand side depends only on the initial pair
\((x,y)\).

The second line of development moves the comparison from one step to the
whole orbit.  Kirk \cite{Kirk2003} introduced asymptotic contractions: a
continuous self-map \(T\) is called an asymptotic contraction if there are
functions
\begin{equation}
\psi_n:[0,\infty)\to[0,\infty)
\end{equation}
such that
\begin{equation}\label{eq:intro-kirk}
d(T^nx,T^ny)\le\psi_n\bigl(d(x,y)\bigr)
\qquad(x,y\in X,\ n\in\mathbb N),
\end{equation}
\(\{\psi_n\}\) converges uniformly on \([0,\infty)\) to a Boyd--Wong
function, and the moduli are not assumed to satisfy \(\psi_n(t)<t\) for
finite \(n\).  Kirk proved that if \(T\) has a bounded orbit, then \(T\) has
a unique fixed point \(z\), and \(T^nx\to z\) for every \(x\in X\).  This is
an asymptotic version of the Boyd--Wong theorem: the initial distance still
appears on the right-hand side of \eqref{eq:intro-kirk}, but it is now
compared with the distance between two whole orbits.

Kirk's theorem has been developed in several directions.
Suzuki \cite{Suzuki2006} replaced the Boyd--Wong modulus by a Meir--Keeler
condition in the asymptotic setting and obtained a theorem that contains both
the Meir--Keeler and the Kirk results.  Kirk and Xu \cite{KirkXu2008}
introduced asymptotic pointwise contractions, in which the modulus is allowed
to depend on the base point:
\begin{equation}\label{eq:intro-kirk-xu}
d(T^nx,T^ny)\le \alpha_n(x)d(x,y),
\qquad \alpha_n(x)\to\alpha(x)<1.
\end{equation}
Lindstr\"om and Ross \cite{LindstromRoss2023} gave a nonstandard proof of
Kirk's theorem.  Bera, Dey, Garai and Raha \cite{Bera2020} obtained common
fixed point theorems for a finite family of mappings by introducing
asymptotic contractions in pair.  Bin Dehaish and Khamsi \cite{Dehaish2017}
studied monotone asymptotic pointwise contractions, while Dianatifar,
Farajzadeh and Golkar \cite{Dianatifar2021} considered asymptotic pointwise
contractions without uniform continuity in modular spaces.  Karmakar, Garai,
Chanda and Dey \cite{Karmakar2022} introduced Reich-type and Chatterjea-type
weak asymptotic contractions and applied them to cantilever beam problems;
Bao, He and Lu \cite{Bao2023} introduced Kannan-type asymptotic contractions
in the sense of Kirk; and Gopal, Mart\'inez-Moreno and Rodr\'iguez-L\'opez
\cite{Gopal2024} developed asymptotic fuzzy contractive mappings in fuzzy
metric spaces.  A systematic account of metric fixed point theory in this
spirit is given in the monograph of Kirk and Shahzad \cite{KirkShahzad2014}.

A further relaxation was proposed by Shi \cite{Shi2026}.  For a self-map
\(T\), put
\begin{equation}\label{eq:intro-P}
P_T(x,y):=\min\{d(x,y),d(x,Ty),d(Tx,y),d(Tx,Ty)\}.
\end{equation}
The lower quantity is
\begin{equation}\label{eq:intro-L}
L_T(x,y):=
\begin{cases}
P_T(x,y),&P_T(x,y)>0,\\
d(Tx,Ty),&P_T(x,y)=0,
\end{cases}
\end{equation}
and the upper quantity is
\begin{equation}\label{eq:intro-U}
U_T(x,y):=\max\{d(x,y),d(Tx,x),d(Ty,y),d(Tx,Ty)\}.
\end{equation}
The corresponding contraction condition is
\begin{equation}\label{eq:intro-shi}
L_T(T^nx,T^ny)\le\psi_n\bigl(U_T(x,y)\bigr),
\end{equation}
where \(\{\psi_n\}\) is locally uniformly convergent to a Boyd--Wong
function and each \(\psi_n\) is bounded on bounded intervals.  By construction
\begin{equation}
L_T(x,y)\le d(Tx,Ty)\le U_T(x,y),
\end{equation}
so \eqref{eq:intro-shi} is a
relaxation of the Kirk condition.  The lower quantity contains a four-point
minimum; when this minimum vanishes, it falls back to the one-step distance
\(d(Tx,Ty)\).  This fallback preserves information on adjacent points of an
orbit, where the four-point minimum is zero.  Shi
\cite{Shi2026} proved that the fixed point conclusion of Kirk's theorem
remains true under \eqref{eq:intro-shi} with the same bounded-orbit
hypothesis.

In this paper we use \(K\)-window versions of the two quantities in
\eqref{eq:intro-L} and \eqref{eq:intro-U}.  For \(K\ge1\), the lower quantity
is built from a minimum over the two \(K\)-windows; when this minimum
vanishes, it descends through the lower levels and at the bottom uses
\eqref{eq:intro-L}.  The upper quantity combines the aligned distances of
the two windows with the increments inside them.  For \(K=1\) the two
quantities reduce to \(L_T\) and \(U_T\).  For a fixed \(K\), this defines a
fixed-window class \(\mathcal C_K\); the union of these classes is denoted by
\(\mathcal C_\omega\).

The window length may depend on the pair of points, provided it is locally
bounded with respect to the metric.  On a bounded orbit, local boundedness
reduces the variable-window condition to a fixed-window condition, so the
asymptotic estimates use uniform constants.  We prove that the fixed point
conclusion of Kirk's theorem holds
in this setting.  The class is strictly larger than \(\mathcal C_\omega\): an
explicit metric tree has component indices that force arbitrarily large
windows while the window function remains locally bounded on bounded distance
sets.

\section{Definitions and the variable-window class}\label{sec:definitions}

This section collects the definitions and elementary estimates that will be
used in the proof of the main theorem.

Throughout, $\N=\{0,1,2,\dots\}$.  Let $(X,d)$ be a metric space and let
$T:X\to X$ be a self-map.  A function
\begin{equation}
\psi:[0,\infty)\to[0,\infty)
\end{equation}
is called a Boyd--Wong function
\cite{BoydWong1969} if it is upper semicontinuous, $\psi(0)=0$, and
$\psi(t)<t$ for every $t>0$.

For $x\in X$, the orbit of $x$ is $\{T^nx:n\in\N\}$.  It is bounded if this
set has finite diameter.

For $x,y\in X$ define
\begin{equation}\label{eq:P}
P_T(x,y):=\min\{d(x,y),d(x,Ty),d(Tx,y),d(Tx,Ty)\}
\end{equation}
and
\begin{equation}\label{eq:LU1}
\begin{gathered}
L_T(x,y):=
\begin{cases}
P_T(x,y),&P_T(x,y)>0,\\[1mm]
d(Tx,Ty),&P_T(x,y)=0,
\end{cases}\\[1mm]
U_T(x,y):=\max\{d(x,y),d(Tx,x),d(Ty,y),d(Tx,Ty)\}.
\end{gathered}
\end{equation}

For $K\ge1$ and $x,y\in X$ put
\begin{equation}\label{eq:PK}
P_T^{(K)}(x,y):=\min_{0\le i,j\le K}d(T^ix,T^jy).
\end{equation}
We define $L_T^{(1)}:=L_T$, and for $K\ge2$,
\begin{equation}\label{eq:LK}
L_T^{(K)}(x,y):=
\begin{cases}
P_T^{(K)}(x,y),&P_T^{(K)}(x,y)>0,\\[1mm]
L_T^{(K-1)}(x,y),&P_T^{(K)}(x,y)=0.
\end{cases}
\end{equation}
Finally, set
\begin{equation}\label{eq:UK}
U_T^{(K)}(x,y):=
\max\Bigl\{
\max_{0\le j\le K}d(T^jx,T^jy),\ 
\max_{0\le j<K}d(T^jx,T^{j+1}x),\ 
\max_{0\le j<K}d(T^jy,T^{j+1}y)
\Bigr\}.
\end{equation}
For $K=1$ this gives $L_T^{(1)}=L_T$ and $U_T^{(1)}=U_T$; these are the two
quantities introduced in \cite{Shi2026}.

\begin{lemma}[Basic properties]\label{lem:basic}
For all $x,y\in X$ and every $K\ge1$ the following assertions hold.
\begin{enumerate}
\item[(i)] $P_T^{(K)},L_T^{(K)},U_T^{(K)}$ are nonnegative and symmetric.
\item[(ii)] $L_T^{(K)}(x,y)\le d(Tx,Ty)\le U_T^{(K)}(x,y)$ and
$d(x,y)\le U_T^{(K)}(x,y)$.
\item[(iii)] For $K\ge2$,
\begin{equation}
L_T^{(K)}(x,y)\le L_T^{(K-1)}(x,y),\qquad
U_T^{(K)}(x,y)\ge U_T^{(K-1)}(x,y).
\end{equation}
\item[(iv)] If $x_n=T^nx_0$ and $d_n=d(x_n,x_{n+1})$, then
\begin{equation}
L_T^{(K)}(x_n,x_{n+1})=d_{n+1},\qquad
U_T^{(K)}(x_n,x_{n+1})=\max_{0\le r\le K}d_{n+r}.
\end{equation}
\end{enumerate}
\end{lemma}

\begin{proof}
(i) Every term is nonnegative, and interchanging $x$ and $y$ only permutes
the terms in the minima and maxima.

(ii) Since $d(Tx,Ty)$ is one of the four terms in \eqref{eq:P},
$P_T(x,y)\le d(Tx,Ty)$.  By \eqref{eq:LU1} this gives $L_T(x,y)\le d(Tx,Ty)$.
Suppose $L_T^{(K-1)}\le d(Tx,Ty)$.  If $P_T^{(K)}(x,y)>0$, then
$L_T^{(K)}(x,y)=P_T^{(K)}(x,y)\le d(Tx,Ty)$ because the minimum in
\eqref{eq:PK} contains the term $i=j=1$.  If $P_T^{(K)}(x,y)=0$, then
$L_T^{(K)}(x,y)=L_T^{(K-1)}(x,y)\le d(Tx,Ty)$.  This gives the first
inequality.  The inequalities involving $U_T^{(K)}$ follow because
$d(x,y)$ and $d(Tx,Ty)$ are aligned terms in \eqref{eq:UK}.

(iii) If $P_T^{(K)}(x,y)>0$, then the minimum in \eqref{eq:PK} is taken over a
larger set than in \eqref{eq:PK} with $K-1$, hence
\begin{equation}
P_T^{(K)}(x,y)\le P_T^{(K-1)}(x,y).
\end{equation}
Moreover $P_T^{(K-1)}(x,y)\ge P_T^{(K)}(x,y)>0$, so
\begin{equation}
L_T^{(K)}(x,y)=P_T^{(K)}(x,y)\le P_T^{(K-1)}(x,y)
=L_T^{(K-1)}(x,y).
\end{equation}
If $P_T^{(K)}(x,y)=0$, then $L_T^{(K)}(x,y)=L_T^{(K-1)}(x,y)$ by definition.
The inequality for $U_T^{(K)}$ is immediate because all terms defining
$U_T^{(K-1)}$ also occur in $U_T^{(K)}$.

(iv) Since $x_{n+1}=Tx_n$, we have $T^1x_n=T^0x_{n+1}$.  Thus
$P_T^{(K)}(x_n,x_{n+1})=0$ for every $K\ge1$.  Iterating \eqref{eq:LK}
gives
\begin{equation}
L_T^{(K)}(x_n,x_{n+1})
=L_T(x_n,x_{n+1})
=d(Tx_n,Tx_{n+1})
=d_{n+1}.
\end{equation}
The aligned distances in \eqref{eq:UK} are $d(T^jx_n,T^jx_{n+1})=d_{n+j}$,
$0\le j\le K$, while the increments are among $d_n,\dots,d_{n+K}$.  This
proves the second equality.
\end{proof}

We also need the finite-window safe estimate.  For $K\ge1$ and $z\in X$ put
\begin{equation}\label{eq:SK}
S_K(z):=\sum_{q=0}^{K-1}d(T^qz,T^{q+1}z).
\end{equation}

\begin{lemma}[Safe estimate]\label{lem:safe}
Let $K\ge1$ and $u,v\in X$.  If $L_T^{(K)}(u,v)>0$, then
\begin{equation}\label{eq:safe}
d(Tu,Tv)\le L_T^{(K)}(u,v)+S_K(u)+S_K(v).
\end{equation}
If $L_T^{(K)}(u,v)=0$, then $d(Tu,Tv)=0$.
\end{lemma}

\begin{proof}
If $L_T^{(K)}(u,v)=d(Tu,Tv)$, then \eqref{eq:safe} is immediate.  Otherwise,
by the recursive definition \eqref{eq:LK}, there is $j\in\{1,\dots,K\}$ such
that $L_T^{(K)}(u,v)=P_T^{(j)}(u,v)>0$.  Choose $0\le i,\ell\le j$ with
$P_T^{(j)}(u,v)=d(T^iu,T^\ell v)$.  By the triangle inequality,
\begin{equation}
d(Tu,Tv)\le d(T^iu,T^\ell v)+d(Tu,T^iu)+d(T^\ell v,Tv).
\end{equation}
If $i=0$, then $d(Tu,T^iu)=d(Tu,u)\le S_K(u)$.  If $i\ge1$, then
\begin{equation}
d(Tu,T^iu)\le\sum_{q=1}^{i-1}d(T^qu,T^{q+1}u)\le S_K(u).
\end{equation}
The same estimate holds for $d(T^\ell v,Tv)$.  This proves \eqref{eq:safe}.

For the last assertion, iterating \eqref{eq:LK} gives
$L_T^{(K)}(u,v)=0$ implies $L_T(u,v)=0$.  Since $L_T(u,v)=0$, the first
branch in \eqref{eq:LU1} cannot occur with a positive value, so
$P_T(u,v)=0$ and $L_T(u,v)=d(Tu,Tv)=0$.
\end{proof}

With the basic estimates at hand, we now define the variable-window class.

\begin{definition}\label{def:A}
Let $\mathcal A$ be the class of continuous self-maps $T$ of metric spaces for
which there exist a function
\begin{equation}
\kappa:X\times X\to\N\setminus\{0\}
\end{equation}
and functions
\begin{equation}
\psi_n:[0,\infty)\to[0,\infty),
\end{equation}
bounded on every bounded interval, such that:
\begin{enumerate}
\item[(a)] $\kappa$ is locally bounded with respect to $d$: for every $R\ge0$,
\begin{equation}\label{eq:kappabound}
\kappa_R:=\sup\{\kappa(x,y):d(x,y)\le R\}<\infty;
\end{equation}
\item[(b)] $(\psi_n)$ converges uniformly on every bounded interval of
$[0,\infty)$ to a Boyd--Wong function $\psi$;
\item[(c)] for all $x,y\in X$ and all $n\in\N$,
\begin{equation}\label{eq:Acondition}
L_T^{(\kappa(x,y))}(T^nx,T^ny)
\le \psi_n\bigl(U_T^{(\kappa(x,y))}(x,y)\bigr).
\end{equation}
\end{enumerate}
\end{definition}

For $K\ge1$, let $\mathcal C_K$ be the subclass of $\mathcal A$ obtained by
requiring $\kappa$ to be the constant $K$.  Thus $T\in\mathcal C_K$ if and
only if there are functions $\psi_n$, bounded on bounded intervals, converging
locally uniformly to a Boyd--Wong function and satisfying
\begin{equation}\label{eq:CK}
L_T^{(K)}(T^nx,T^ny)\le \psi_n\bigl(U_T^{(K)}(x,y)\bigr)
\qquad(x,y\in X,\ n\ge0).
\end{equation}
Set
\begin{equation}\label{eq:Comega}
\mathcal C_\omega:=\bigcup_{K\ge1}\mathcal C_K.
\end{equation}
Then $\mathcal C_\omega\subseteq\mathcal A$.
For $K=1$, $\mathcal C_1$ is the locally bounded form of the class introduced
in \cite{Shi2026}.

\section{Proof of the fixed point theorem}\label{sec:proof}

This section establishes the fixed point theorem.  We first replace the
moduli by monotone majorants, then reduce the variable window to a fixed
window on a bounded orbit, and finally combine the resulting estimates.

We begin with the monotone majorants of the moduli.

\begin{lemma}[Monotone majorant]\label{lem:majorant}
Let $(\psi_n)$ be bounded on bounded intervals and converge uniformly on every
bounded interval to a Boyd--Wong function $\psi$.  For $t\ge0$ put
\begin{equation}
h_n(t):=\sup_{0\le s\le t}\psi_n(s),\qquad
h(t):=\sup_{0\le s\le t}\psi(s).
\end{equation}
Then each $h_n$ is finite and nondecreasing, $h_n\ge\psi_n$, and
$h_n\to h$ uniformly on every bounded interval.  Moreover, $h$ is a
nondecreasing Boyd--Wong function.
\end{lemma}

\begin{proof}
Since each $\psi_n$ is bounded on bounded intervals, $h_n$ is finite.  It is
nondecreasing by definition and satisfies $h_n\ge\psi_n$.  For $M>0$,
\begin{equation}
\sup_{0\le t\le M}|h_n(t)-h(t)|
\le\sup_{0\le s\le M}|\psi_n(s)-\psi(s)|\longrightarrow0,
\end{equation}
so $h_n\to h$ uniformly on $[0,M]$.

Clearly $h$ is nondecreasing and $h(0)=\psi(0)=0$.  For $t>0$ and
$0\le s\le t$, we have $\psi(s)<t$: this is clear for $s=0$ and for
$0<s\le t$, since $\psi(s)<s\le t$ and $\psi(t)<t$.  Hence $h(t)\le t$.
If $h(t)=t$, there is a sequence $s_k\in[0,t]$ with $\psi(s_k)\to t$.  Since
$\psi(s_k)<s_k\le t$, we have $s_k\to t$, and upper semicontinuity of
$\psi$ yields $t\le\psi(t)$, a contradiction.  Thus $h(t)<t$ for $t>0$.

It remains to prove right continuity.  Fix $t\ge0$ and $\eps>0$.  By upper
semicontinuity of $\psi$ at $t$, there is $\delta>0$ such that
\begin{equation}
\psi(s)\le\psi(t)+\eps\le h(t)+\eps
\qquad(t\le s\le t+\delta).
\end{equation}
For $t<u<t+\delta$,
\begin{equation}
h(u)=\max\Bigl\{h(t),\,\sup_{t<s\le u}\psi(s)\Bigr\}
\le h(t)+\eps.
\end{equation}
Letting $u\downarrow t$ gives $h(t+)\le h(t)$.  Since $h$ is nondecreasing,
$h(t)\le h(t+)$, and therefore $h(t+)=h(t)$.  Thus $h$ is right continuous.
Being nondecreasing and right continuous, $h$ is upper semicontinuous.
\end{proof}

On any bounded set the variable window can be replaced by one fixed window.

\begin{lemma}[Bounded-set reduction]\label{lem:reduction}
Let $T\in\mathcal A$, let $B\subseteq X$ be nonempty and bounded, put
$D:=\operatorname{diam}(B)$ and $K_D:=\kappa_D$.  Let $h_n$ be the monotone
majorants of $\psi_n$ from Lemma~\ref{lem:majorant}.  Then, for all
$x,y\in B$ and all $n$,
\begin{equation}\label{eq:reduction}
L_T^{(K_D)}(T^nx,T^ny)
\le h_n\bigl(U_T^{(K_D)}(x,y)\bigr).
\end{equation}
\end{lemma}

\begin{proof}
For $x,y\in B$ we have $d(x,y)\le D$, hence $\kappa(x,y)\le K_D$.  By
Lemma~\ref{lem:basic}(iii),
\begin{equation}
L_T^{(K_D)}(T^nx,T^ny)\le L_T^{(\kappa(x,y))}(T^nx,T^ny)
\end{equation}
and
\begin{equation}
U_T^{(\kappa(x,y))}(x,y)\le U_T^{(K_D)}(x,y).
\end{equation}
Using \eqref{eq:Acondition} and the monotonicity of $h_n$,
\begin{equation}
L_T^{(K_D)}(T^nx,T^ny)
\le \psi_n\bigl(U_T^{(\kappa(x,y))}(x,y)\bigr)
\le h_n\bigl(U_T^{(\kappa(x,y))}(x,y)\bigr)
\le h_n\bigl(U_T^{(K_D)}(x,y)\bigr).
\end{equation}
This proves \eqref{eq:reduction}.
\end{proof}

We now establish a localized convergence statement.

\begin{lemma}[Localized convergence]\label{lem:local}
Let \(X\) be complete, let \(T:X\to X\) be continuous, let
$B\subseteq X$ be nonempty, bounded and forward invariant, let $K_0\ge1$, and let
$(\eta_n)$ be a sequence of nonnegative functions, bounded on every bounded
interval, converging uniformly on every bounded interval to a nondecreasing
Boyd--Wong function $\eta$.  Assume that
\begin{equation}\label{eq:localcond}
L_T^{(K_0)}(T^nx,T^ny)
\le \eta_n\bigl(U_T^{(K_0)}(x,y)\bigr)
\qquad(x,y\in B,\ n\ge0).
\end{equation}
Then every orbit starting in $B$ is Cauchy and converges to a fixed point of
$T$.
\end{lemma}

\begin{proof}
Let $x_0\in B$ and put $x_n:=T^nx_0$, $d_n:=d(x_n,x_{n+1})$.  Since $B$ is
forward invariant, the orbit is contained in $B$.
Because \(\eta\) is nondecreasing and upper semicontinuous, it is right
continuous; this will be used below.

\smallskip
\noindent\textbf{Step 1: $d_n\to0$.}
By Lemma~\ref{lem:basic}(iv), for every $n$,
\begin{equation}
L_T^{(K_0)}(x_n,x_{n+1})=d_{n+1},\qquad
U_T^{(K_0)}(x_n,x_{n+1})=M_n:=\max_{0\le r\le K_0}d_{n+r}.
\end{equation}
Applying \eqref{eq:localcond} to the pair $(x_n,x_{n+1})$ with shift $m$
gives
\begin{equation}\label{eq:step1}
d_{n+m+1}\le\eta_m(M_n).
\end{equation}
Let $r:=\limsup_{n\to\infty}d_n$.  Since each shifted sequence
$(d_{n+s})$ has the same limsup $r$, and $M_n$ is the maximum of the finitely
many sequences $(d_{n+s})$, $0\le s\le K_0$, we have
\begin{equation}
\limsup_{n\to\infty}M_n=r.
\end{equation}
The orbit is bounded, hence all $M_n$ lie in a fixed bounded interval.  Let
$\eps>0$.  By uniform convergence of $\eta_m$ to $\eta$ on bounded intervals,
there is $M$ such that for all $m\ge M$ and all $t$ in this bounded interval,
\begin{equation}
\eta_m(t)\le\eta(t)+\eps.
\end{equation}
Choose $N$ such that $M_n\le r+\eps$ for all $n\ge N$.  For $n\ge\max\{M+1,N\}$,
taking $m=n$ and $m=n-1$ in \eqref{eq:step1} yields
\begin{equation}
d_{2n+1}\le\eta(r+\eps)+\eps,\qquad
d_{2n}\le\eta(r+\eps)+\eps.
\end{equation}
Thus the limsup of each of the even and odd subsequences is at most
$\eta(r+\eps)+\eps$, and hence
\begin{equation}
r\le\eta(r+\eps)+\eps.
\end{equation}
Letting $\eps\to0^+$ and using right continuity of $\eta$ gives
$r\le\eta(r)$.  If $r>0$, then $\eta(r)<r$, a contradiction.  Therefore
$r=0$, that is, $d_n\to0$.

\smallskip
\noindent\textbf{Step 2: the orbit is Cauchy.}
For $n\ge0$ set
\begin{equation}
a_n:=\sup_{p\ge1}d(x_n,x_{n+p}).
\end{equation}
Since $B$ is bounded, $a_n\le\operatorname{diam}(B)<\infty$ for all $n$.

Let $\eps>0$.  By Step~1 there is $N$ such that $d_j\le\eps$ for all
$j\ge N$.  Let $D:=\operatorname{diam}(B)$.  Choose $m$ so large that
\begin{equation}
\eta_m(t)\le\eta(t)+\eps
\qquad(0\le t\le D+2K_0\eps).
\end{equation}
Fix $n\ge N$ and $p\ge1$.  Put
\begin{equation}
u:=T^mx_n=x_{n+m},\qquad v:=T^mx_{n+p}=x_{n+m+p}.
\end{equation}
Applying \eqref{eq:localcond} to the pair $(x_n,x_{n+p})$ with shift $m$
gives
\begin{equation}\label{eq:step2}
L_T^{(K_0)}(u,v)
\le\eta_m\bigl(U_T^{(K_0)}(x_n,x_{n+p})\bigr).
\end{equation}
For $0\le j\le K_0$,
\begin{equation}
d(T^jx_n,T^jx_{n+p})
=d(x_{n+j},x_{n+p+j})
\le a_n+2j\eps
\le a_n+2K_0\eps.
\end{equation}
The increments in $U_T^{(K_0)}(x_n,x_{n+p})$ are at most $\eps$.  Hence
\begin{equation}\label{eq:Ubound}
U_T^{(K_0)}(x_n,x_{n+p})\le a_n+2K_0\eps.
\end{equation}
Since $u$ and $v$ lie in the tail after time $n$, every increment of their
first $K_0$ steps is at most $\eps$.  Thus
\begin{equation}
S_{K_0}(u)\le K_0\eps,\qquad S_{K_0}(v)\le K_0\eps.
\end{equation}
If $L_T^{(K_0)}(u,v)>0$, Lemma~\ref{lem:safe} gives
\begin{equation}
d(Tu,Tv)\le L_T^{(K_0)}(u,v)+2K_0\eps.
\end{equation}
If $L_T^{(K_0)}(u,v)=0$, the same lemma gives $d(Tu,Tv)=0$, so the estimate
holds in either case.  Combining this with \eqref{eq:step2},
\eqref{eq:Ubound}, and the choice of $m$, we obtain
\begin{equation}
d(T^{n+m+1}x_0,T^{n+p+m+1}x_0)
\le\eta\bigl(a_n+2K_0\eps\bigr)+(2K_0+1)\eps.
\end{equation}
The right-hand side is independent of $p\ge1$.  Taking the supremum over $p$
gives
\begin{equation}\label{eq:a_rec}
a_{n+m+1}\le\eta\bigl(a_n+2K_0\eps\bigr)+(2K_0+1)\eps.
\end{equation}
Let $A:=\limsup_{n\to\infty}a_n$.  Since $a_n\le D$, $A$ is finite.  For any
$\delta>0$ we have $a_n\le A+\delta$ for all sufficiently large $n$.  Since
$\eta$ is nondecreasing, \eqref{eq:a_rec} yields
\begin{equation}
A\le\eta\bigl(A+\delta+2K_0\eps\bigr)+(2K_0+1)\eps.
\end{equation}
Letting $\delta\to0^+$ and using right continuity of $\eta$ gives
\begin{equation}
A\le\eta\bigl(A+2K_0\eps\bigr)+(2K_0+1)\eps.
\end{equation}
Letting $\eps\to0^+$ gives $A\le\eta(A)$.  If $A>0$, then
$\eta(A)<A$, a contradiction.  Hence $A=0$, so $a_n\to0$ and the orbit is
Cauchy.  By completeness of $X$, there is $z\in X$ with $x_n\to z$.  Since $T$
is continuous, $Tz=z$.
\end{proof}

\begin{theorem}\label{thm:main}
Let $(X,d)$ be complete, let $T\in\mathcal A$, and suppose that $T$ has a
bounded orbit.  Then $T$ has a unique fixed point $z$, and $T^nx\to z$ for
every $x\in X$.
\end{theorem}

\begin{proof}[Proof of Theorem~\ref{thm:main}]
Let $x_0\in X$ have a bounded orbit and put $B_0:=\{T^nx_0:n\ge0\}$.  Then
$B_0$ is bounded and forward invariant.  Let $D=\operatorname{diam}(B_0)$,
$K_D=\kappa_D$, and let $h_n$ be the monotone majorants of $\psi_n$.  By
Lemma~\ref{lem:reduction}, the orbit satisfies \eqref{eq:localcond} with
$K_0=K_D$ and $\eta_n=h_n$.  Lemma~\ref{lem:local} shows that $T^nx_0$
converges to a fixed point $z$.

We prove uniqueness.  Let $p,q$ be fixed points with $d(p,q)>0$.  For
$K:=\kappa(p,q)$, the definitions give
\begin{equation}
P_T^{(K)}(p,q)=d(p,q)>0,\qquad
L_T^{(K)}(p,q)=d(p,q),\qquad U_T^{(K)}(p,q)=d(p,q).
\end{equation}
Applying \eqref{eq:Acondition} to the pair $(p,q)$ and letting $n\to\infty$
gives
\begin{equation}
d(p,q)\le\psi(d(p,q))<d(p,q),
\end{equation}
a contradiction.  Hence $T$ has at most one fixed point.

It remains to prove convergence from an arbitrary $y\in X$.  Put
$y_n:=T^ny$, $b_n:=d(y_n,z)$ and $e_n:=d(y_n,y_{n+1})$.  Let
$K_1:=\kappa(y,z)$ and $K_2:=\kappa(y,Ty)$.  By \eqref{eq:Acondition} applied
to $(y,z)$, and by the uniform boundedness of the moduli on bounded
intervals, there is $C<\infty$, independent of $n$, such that
\begin{equation}
L_T^{(K_1)}(y_n,z)\le C\qquad(n\ge0).
\end{equation}
Since $z$ is fixed,
\begin{equation}
P_T^{(K_1)}(y_n,z)=\min_{0\le i\le K_1}b_{n+i}.
\end{equation}
If this minimum is positive, it equals $L_T^{(K_1)}(y_n,z)$ and is at most
$C$; if it is zero, it is trivially at most $C$.  Hence every block of
$K_1+1$ consecutive terms of $(b_n)$ contains a term at most $C$.

Applying \eqref{eq:Acondition} to $(y,Ty)$ and using Lemma~\ref{lem:basic}(iv)
gives
\begin{equation}
e_{n+1}\le\psi_n\bigl(U_T^{(K_2)}(y,Ty)\bigr)\le C_1
\qquad(n\ge0)
\end{equation}
for some finite $C_1$, again independent of $n$.  Since
\begin{equation}
|b_{n+1}-b_n|\le d(y_{n+1},y_n)=e_n,
\end{equation}
and every block of length $K_1+1$ has a term at most $C$, the sequence
$(b_n)$ is bounded.  More explicitly, if $I_j$ denotes the block
$\{j(K_1+1),\dots,(j+1)(K_1+1)-1\}$ and $m_j\in I_j$ is chosen with
$b_{m_j}\le C$, then for every $n\in I_j$,
\begin{equation}
b_n\le b_{m_j}+\sum_{q=\min\{n,m_j\}}^{\max\{n,m_j\}-1}e_q
\le C+K_1\max\{e_0,C_1\}.
\end{equation}
Since
\begin{equation}
d(y_p,y_q)\le b_p+b_q,
\end{equation}
this bound also shows that the orbit of \(y\) is bounded.  Applying
Lemma~\ref{lem:reduction} to this orbit and then Lemma~\ref{lem:local}, we
obtain $y_n\to w$ for some fixed point $w$ of $T$.  By uniqueness $w=z$.
\end{proof}

\section{Strictness and examples}\label{sec:strict}

In this section we construct a map $T\in\mathcal A$ which belongs to no
fixed-window class $\mathcal C_K$.  This will show that
$\mathcal C_\omega\subsetneq\mathcal A$.

For integers $k\ge1$ and $R\ge1$, let $\Gamma_{k,R}$ be a finite path with
vertices
\begin{equation}
v_{0,k,R}=0,\ v_{1,k,R},\dots,v_{R+k+1,k,R},
\end{equation}
where all vertices $v_{0,k,R}$ are identified with a common root $0$.  The
edge lengths are
\begin{equation}\label{eq:edges}
e_{j,k,R}:=
\begin{cases}
kj,&1\le j\le R,\\
k,&R<j\le R+k+1.
\end{cases}
\end{equation}
Thus, moving outward from the root, the lengths are
\begin{equation}
k,\,2k,\,\dots,\,Rk,\ \underbrace{k,\dots,k}_{k+1\text{ times}}.
\end{equation}
Let $X$ be the set of all vertices of all paths $\Gamma_{k,R}$, including the
common root, equipped with the tree metric: on one branch the distance is the
sum of the intervening edge lengths, and between points in different branches
it is the sum of their distances to the root.

All edge lengths are at least $1$.  Thus distinct points of $X$ have distance
at least $1$, so every Cauchy sequence in $X$ is eventually constant.  Hence
$X$ is complete, and every point of $X$ is isolated.

Define $T:X\to X$ by
\begin{equation}\label{eq:T}
T(v_{j,k,R})=v_{j-1,k,R}\quad(j\ge1),\qquad T(0)=0.
\end{equation}
Then $T$ is continuous, $0$ is its unique fixed point, and every orbit is
finite and converges to $0$.

For a point $x=v_{j,k,R}$ define its height by $h(x)=j$, and set $h(0)=0$.
The integer $k$ will be called the component index of the branch.  The root is
assigned component index $0$.

\begin{lemma}\label{lem:height}
Let $x$ and $y$ belong to components $k$ and $\ell$, respectively, with
$x\ne y$.  Put
\begin{equation}
\kappa(x,y):=\max\{k,\ell\}+1.
\end{equation}
If
\begin{equation}
U_T^{(\kappa(x,y))}(x,y)\le t,
\end{equation}
then
\begin{equation}
h(x),h(y)\le 2t+1.
\end{equation}
\end{lemma}

\begin{proof}
We prove the estimate for $x$; the proof for $y$ is symmetric.  If $x=0$ the
assertion is trivial.  Put $j:=h(x)$.  Since the edge from $x$ to $Tx$ has
length at least $k$, the quantity $U_T^{(\kappa(x,y))}(x,y)$ is at least $k$;
hence $k\le t$.  Also $\kappa(x,y)\ge k+1$, so
\begin{equation}
U_T^{(k+1)}(x,y)\le U_T^{(\kappa(x,y))}(x,y)\le t.
\end{equation}
We consider three cases.

If $j\le k$, then $j\le k\le t/k+k+1$.

Suppose next that $j\le R$ and $j>k$.  Then the increment $d(x,Tx)$ is the
edge of length $kj$, so $j\le t/k$.

Suppose $R<j\le R+k$ with $j>k$.  Then the $k$-th increment is the edge at
height $j-k$.  Since $1\le j-k\le R$, its length is $k(j-k)$, so
$j\le t/k+k$.

Finally, if $j=R+k+1$, then $T^{k+1}x=v_{R,k,R}$.  Because $x\ne y$, the path
from $T^{k+1}x$ to $T^{k+1}y$ contains an edge of length at least $kR$: if
$y$ lies in the same branch, the path crosses the edge of length $kR$; if $y$
lies in another branch or component, the path passes through the root and its
length is even larger.  Hence the aligned distance at time $k+1$ is at least
$kR$, and $j\le t/k+k+1$.

In all cases,
\begin{equation}
j\le \frac tk+k+1\le 2t+1,
\end{equation}
because $k\le t$.  This proves the lemma.
\end{proof}

For $t>0$ put
\begin{equation}\label{eq:MD}
M(t):=\lfloor 2t+1\rfloor,\qquad
D(t):=t\,M(t)(M(t)+1).
\end{equation}
Define
\begin{equation}\label{eq:psi}
\psi_n(0):=0,\qquad
\psi_n(t):=
\begin{cases}
D(t),&t>0,\ n\le M(t),\\
0,&t>0,\ n>M(t).
\end{cases}
\end{equation}

\begin{lemma}\label{lem:psi}
Each $\psi_n$ is bounded on every bounded interval, and
$\psi_n\to0$ uniformly on every bounded interval.
\end{lemma}

\begin{proof}
Let $T>0$ and $0\le t\le T$.  Then $M(t)\le M(T)$ and
\begin{equation}
D(t)=tM(t)(M(t)+1)\le T M(T)(M(T)+1).
\end{equation}
Hence each $\psi_n$ is bounded on $[0,T]$.  If $n>M(T)$ and $0\le t\le T$, then
$n>M(t)$, so $\psi_n(t)=0$.  Thus $\psi_n\to0$ uniformly on $[0,T]$.  The zero
function is a Boyd--Wong function.
\end{proof}

Now define $\kappa:X\times X\to\N\setminus\{0\}$ by
\begin{equation}\label{eq:kappaX}
\kappa(x,x):=1,\qquad
\kappa(x,y):=\max\{k,\ell\}+1\quad(x\ne y).
\end{equation}
where for $x\ne y$ the points \(x\) and \(y\) lie in components $k$ and
$\ell$, respectively.
If $x\ne y$, then $d(x,y)\ge\max\{k,\ell\}$, so
$\kappa(x,y)\le d(x,y)+1$.  Hence $\kappa$ is locally bounded with respect to
$d$.

\begin{proposition}\label{prop:inA}
The map $T$ defined by \eqref{eq:T} belongs to $\mathcal A$ with the window
function \eqref{eq:kappaX} and the moduli \eqref{eq:psi}.
\end{proposition}

\begin{proof}
If $x=y$, then $L_T^{(\kappa(x,y))}(x,x)=0$, while
$\psi_n\bigl(U_T^{(\kappa(x,y))}(x,x)\bigr)\ge0$; hence
\eqref{eq:Acondition} is trivial.

Let $x\ne y$ and set $t:=U_T^{(\kappa(x,y))}(x,y)$.  If $t=0$, then $x=y$,
contrary to the assumption.  Thus $t>0$; in fact \(t\ge1\), because every
nonzero distance in \(X\) is at least \(1\).  By Lemma~\ref{lem:height},
\begin{equation}
h(x),h(y)\le M(t).
\end{equation}
Let $n\in\N$.  If $n>M(t)$, then $T^nx=T^ny=0$, and the left-hand side of
\eqref{eq:Acondition} is zero.  If $n\le M(t)$, then both $T^{n+1}x$ and
$T^{n+1}y$ have height at most $M(t)$, and their component indices are at most
$t$.  For a point of height $r\le M(t)$ in a component with index $k\le t$,
the root distance is at most
\begin{equation}
\sum_{q=1}^{r}kq\le t\sum_{q=1}^{M(t)}q
=\frac{tM(t)(M(t)+1)}2.
\end{equation}
Hence the distance between two such points is at most
$D(t)=tM(t)(M(t)+1)$.  Using Lemma~\ref{lem:basic}(ii),
\begin{equation}
L_T^{(\kappa(x,y))}(T^nx,T^ny)
\le d(T^{n+1}x,T^{n+1}y)
\le D(t)=\psi_n(t).
\end{equation}
This proves \eqref{eq:Acondition}.  Therefore $T\in\mathcal A$.
\end{proof}

\begin{proposition}\label{prop:notCK}
For every $j\ge1$, $T\notin\mathcal C_j$.  Consequently
$T\notin\mathcal C_\omega$.
\end{proposition}

\begin{proof}
Fix $j\ge1$ and consider the component indexed by $j$.  For $R\ge1$ put
\begin{equation}
x_R:=v_{R+j,j,R},\qquad y_R:=v_{R+j+1,j,R}.
\end{equation}
The aligned distances \(d(T^q x_R,T^q y_R)\), $0\le q\le j$, are edges in the
outer block of length $j$, and the increments appearing in
$U_T^{(j)}(x_R,y_R)$ are also edges of length $j$.  Hence
\begin{equation}
U_T^{(j)}(x_R,y_R)=j.
\end{equation}
After $j$ iterations,
\begin{equation}
T^jx_R=v_{R,j,R},\qquad T^jy_R=v_{R+1,j,R}.
\end{equation}
Since
\begin{equation}
T v_{R+1,j,R}=v_{R,j,R},
\end{equation}
Lemma~\ref{lem:basic}(iv) applied to the
pair \((T^jy_R,T^jx_R)\), together with the symmetry in
Lemma~\ref{lem:basic}(i), gives
\begin{equation}
L_T^{(j)}(T^jx_R,T^jy_R)
=d(Tv_{R,j,R},Tv_{R+1,j,R})
=d(v_{R-1,j,R},v_{R,j,R})
=e_{R,j,R}=jR.
\end{equation}
If $T\in\mathcal C_j$, applying \eqref{eq:CK} to the pair $(x_R,y_R)$ with
shift $n=j$ gives
\begin{equation}
jR\le\psi_j\bigl(U_T^{(j)}(x_R,y_R)\bigr)=\psi_j(j)
\qquad(R\ge1),
\end{equation}
which is impossible because $\psi_j(j)$ is finite.  Thus
$T\notin\mathcal C_j$.  Since $j\ge1$ was arbitrary, $T\notin\mathcal C_\omega$.
\end{proof}

By \eqref{eq:Comega}, Proposition~\ref{prop:inA}, and
Proposition~\ref{prop:notCK}, we obtain
\begin{equation}
\mathcal C_\omega\subsetneq\mathcal A.
\end{equation}

We now give examples.

\begin{example}\label{ex:C2C1}
Let \(Y\) be the tree with vertices
\begin{equation}
w_{0,R}=0,w_{1,R},\dots,w_{R+2,R}\qquad(R\ge1).
\end{equation}
The edge from
\(w_{j-1,R}\) to \(w_{j,R}\) has length
\begin{equation}\label{eq:C2-edge}
e_{j,R}:=
\begin{cases}
j,&1\le j\le R,\\
1,&R<j\le R+2.
\end{cases}
\end{equation}
Equip \(Y\) with the path metric, define \(T_1:Y\to Y\) by
\begin{equation}\label{eq:C2-map}
T_1(w_{j,R})=w_{j-1,R}\quad(j\ge1),\qquad T_1(0)=0,
\end{equation}
and put
\begin{equation}
h(w_{j,R}):=j,\qquad h(0):=0.
\end{equation}
Then
\(T_1\in\mathcal C_2\setminus\mathcal C_1\).

To verify that \(T_1\in\mathcal C_2\), let \(x,y\in Y\) satisfy
\begin{equation}
U_{T_1}^{(2)}(x,y)\le t.
\end{equation}
If \(x=y\), then
\begin{equation}
L_{T_1}^{(2)}(T_1^nx,T_1^ny)=0,
\end{equation}
and the required estimate is trivial.
Assume \(x\ne y\).  Since every nonzero distance in \(Y\) is at least \(1\),
we have \(t\ge1\).  The case \(x=0\) is immediate, so write \(x=w_{j,R}\).
If \(j\le R\), then
\begin{equation}
d(x,T_1x)=j\le U_{T_1}^{(2)}(x,y)\le t.
\end{equation}
If \(j=R+1\),
then
\begin{equation}
T_1x=w_{R,R},\qquad T_1^2x=w_{R-1,R},\qquad
d(T_1x,T_1^2x)=R.
\end{equation}
The increment \(d(T_1x,T_1^2x)=R\) appears in
\(U_{T_1}^{(2)}(x,y)\).  Hence
\begin{equation}
U_{T_1}^{(2)}(x,y)\ge d(T_1x,T_1^2x)=R,
\end{equation}
and \(R\le t\).  If \(j=R+2\), then
\begin{equation}
T_1^2x=w_{R,R}.
\end{equation}
Since \(T_1^2y\) has height at most \(R\) and
\(T_1^2y\ne w_{R,R}\) (otherwise \(y=x\)), the path between \(T_1^2x\) and
\(T_1^2y\) contains the edge of length \(R\).  Hence
\begin{equation}
U_{T_1}^{(2)}(x,y)\ge R,
\end{equation}
so \(R\le t\).  In all three cases \(j\le t+2\).
Since \(t\ge1\), we have \(t+2\le2t+1\).  The same argument applies to \(y\).
Thus
\begin{equation}\label{eq:C2-height}
h(x),h(y)\le 2t+1.
\end{equation}
Let \(M(t)\) and \(D(t)\) be as in \eqref{eq:MD}, and let \(\psi_n\) be as in
\eqref{eq:psi}.  Since \(h(x),h(y)\) are integers and at most \(2t+1\), they
are at most
\begin{equation}
M(t)=\lfloor2t+1\rfloor.
\end{equation}
Thus, if \(n>M(t)\), then \eqref{eq:C2-height} implies
\begin{equation}
T_1^nx=T_1^ny=0,
\end{equation}
so
\begin{equation}
L_{T_1}^{(2)}(T_1^nx,T_1^ny)=0.
\end{equation}
If \(0\le n\le M(t)\), then both
points \(T_1^{n+1}x\) and \(T_1^{n+1}y\) have height at most \(M(t)\), and
their distance is at most \(D(t)\).  Indeed, a point of height at most
\(M(t)\) has distance from the root at most
\begin{equation}
\sum_{q=1}^{M(t)}q=\frac{M(t)(M(t)+1)}2.
\end{equation}
Hence the distance between two such points is at most
\begin{equation}
M(t)(M(t)+1)\le tM(t)(M(t)+1)=D(t),
\end{equation}
because \(t\ge1\).  By Lemma~\ref{lem:basic}(ii),
\begin{equation}\label{eq:C2-L}
L_{T_1}^{(2)}(T_1^nx,T_1^ny)
\le d(T_1^{n+1}x,T_1^{n+1}y)
\le D(t)=\psi_n(t).
\end{equation}
Thus \(T_1\in\mathcal C_2\).

To see that \(T_1\notin\mathcal C_1\), put
\begin{equation}\label{eq:C2-pair}
x_R:=w_{R+1,R},\qquad y_R:=w_{R+2,R}.
\end{equation}
The two outer edges have length \(1\), hence
\begin{equation}\label{eq:C2-U}
U_{T_1}^{(1)}(x_R,y_R)=1.
\end{equation}
On the other hand,
\begin{equation}
T_1x_R=w_{R,R},\qquad T_1y_R=w_{R+1,R},\qquad
T_1^2y_R=w_{R,R}=T_1x_R.
\end{equation}
Thus the minimum in the definition of \(P_{T_1}(T_1x_R,T_1y_R)\) is zero, and
the fallback formula gives
\begin{equation}\label{eq:C2-L1}
L_{T_1}^{(1)}(T_1x_R,T_1y_R)
=d(T_1^2x_R,T_1^2y_R)
=d(w_{R-1,R},w_{R,R})
=R.
\end{equation}
If \(T_1\in\mathcal C_1\), then \eqref{eq:CK} with \(K=1\) and \(n=1\)
would imply
\begin{equation}\label{eq:C2-contradiction}
R=L_{T_1}^{(1)}(T_1x_R,T_1y_R)
\le\psi_1\bigl(U_{T_1}^{(1)}(x_R,y_R)\bigr)
=\psi_1(1)
\end{equation}
for every \(R\ge1\).  This is impossible because \(\psi_1(1)\) is finite.
Thus \(T_1\notin\mathcal C_1\).
\end{example}

\begin{example}\label{ex:l1}
Let \(Z\subset\ell^1\) consist of the zero vector and the vectors
\(x_{j,R}\), where \(R\ge1\) and \(1\le j\le R+2\).  Index the coordinates
of \(\ell^1\) by the pairs \((R,q)\) with \(R\ge1\) and \(1\le q\le R+2\).
Set
\begin{equation}\label{eq:l1-coordinates}
(x_{j,R})_{R,q}:=
\begin{cases}
q,&1\le q\le\min\{j,R\},\\
1,&R<q\le j,\\
0,&\text{otherwise}.
\end{cases}
\end{equation}
and define \(S:Z\to Z\) by
\begin{equation}\label{eq:l1-map}
S(x_{j,R})=x_{j-1,R}\quad(j\ge1),\qquad S(0)=0.
\end{equation}
Put
\begin{equation}
h(x_{j,R}):=j,\qquad h(0):=0.
\end{equation}
Then
\(S\in\mathcal C_2\setminus\mathcal C_1\).

Indeed, \(Z\) is a tree with edge lengths \(q\) for \(1\le q\le R\) and
length \(1\) for \(R<q\le R+2\); its path metric is the \(\ell^1\)-metric.
All edge lengths are at least \(1\), so \(Z\) is complete and hence closed in
\(\ell^1\).
To verify that \(S\in\mathcal C_2\), let \(x,y\in Z\) satisfy
\begin{equation}
U_S^{(2)}(x,y)\le t.
\end{equation}
If \(x=y\), the required estimate is trivial.
Assume \(x\ne y\); then \(t\ge1\).  The case \(x=0\) is immediate, so write
\(x=x_{j,R}\).  If \(j\le R\), then
\begin{equation}
d(x,Sx)=j\le U_S^{(2)}(x,y)\le t.
\end{equation}
If \(j=R+1\), then
\begin{equation}
Sx=x_{R,R},\qquad S^2x=x_{R-1,R},\qquad d(Sx,S^2x)=R.
\end{equation}
The increment \(d(Sx,S^2x)=R\) appears in \(U_S^{(2)}(x,y)\).  Hence
\begin{equation}
U_S^{(2)}(x,y)\ge d(Sx,S^2x)=R,
\end{equation}
and \(R\le t\).  If \(j=R+2\), then
\begin{equation}
S^2x=x_{R,R}.
\end{equation}
Since \(S^2y\) has height at most \(R\) and
\(S^2y\ne x_{R,R}\) (otherwise \(y=x\)), the path between \(S^2x\) and
\(S^2y\) contains the edge of length \(R\).  Hence
\begin{equation}
U_S^{(2)}(x,y)\ge R,
\end{equation}
and \(R\le t\).  In all three
cases \(j\le t+2\).  Since \(t\ge1\), \(t+2\le2t+1\).  The same argument
applies to \(y\).  Hence
\begin{equation}\label{eq:l1-height}
h(x),h(y)\le 2t+1.
\end{equation}
Let \(M(t)\) and \(D(t)\) be as in \eqref{eq:MD}, and let \(\psi_n\) be as in
\eqref{eq:psi}.  Since \(h(x),h(y)\) are integers and at most \(2t+1\), they
are at most
\begin{equation}
M(t)=\lfloor2t+1\rfloor.
\end{equation}
Thus, if \(n>M(t)\), then \eqref{eq:l1-height} implies
\begin{equation}
S^nx=S^ny=0,
\end{equation}
so
\begin{equation}
L_S^{(2)}(S^nx,S^ny)=0.
\end{equation}
If \(0\le n\le M(t)\), then
both \(S^{n+1}x\) and \(S^{n+1}y\) have height at most \(M(t)\), and their
distance is at most \(D(t)\).  Indeed, a point of height at most \(M(t)\) has
distance from the root at most
\begin{equation}
\sum_{q=1}^{M(t)}q=\frac{M(t)(M(t)+1)}2,
\end{equation}
so the distance between two such points is at most
\begin{equation}
M(t)(M(t)+1)\le tM(t)(M(t)+1)=D(t),
\end{equation}
because \(t\ge1\).  Hence
\begin{equation}
L_S^{(2)}(S^nx,S^ny)
\le d(S^{n+1}x,S^{n+1}y)
\le D(t)=\psi_n(t),
\end{equation}
and \(S\in\mathcal C_2\).

For \(R\ge1\), put
\begin{equation}\label{eq:l1-pair}
x_R:=x_{R+1,R},\qquad y_R:=x_{R+2,R}.
\end{equation}
Then
\begin{equation}
U_S^{(1)}(x_R,y_R)=1,\qquad Sx_R=x_{R,R},\qquad Sy_R=x_{R+1,R},
\end{equation}
and
\begin{equation}
L_S^{(1)}(Sx_R,Sy_R)
=d(S^2x_R,S^2y_R)
=d(x_{R-1,R},x_{R,R})
=R.
\end{equation}
If \(S\in\mathcal C_1\), then \(R\le\psi_1(1)\) for every \(R\ge1\), a
contradiction.  Thus \(S\notin\mathcal C_1\).
\end{example}

\begin{example}\label{ex:NA}
Let
\begin{equation}
E=\ell^\infty(\mathbb Q_2).
\end{equation}
For \(R\ge1\), let
\begin{equation}
w_{0,R}=0,w_{1,R},\dots,w_{R+2,R}
\end{equation}
be the vertices of a branch with edge lengths
\begin{equation}\label{eq:NA-edges}
e_{q,R}:=
\begin{cases}
2^q,&1\le q\le R,\\
1,&R<q\le R+2.
\end{cases}
\end{equation}
Let \(K\) be the union of all these branches with the common root \(0\).  For
two distinct vertices on the same branch put
\begin{equation}\label{eq:NA-dK}
d_K(w_{i,R},w_{j,R})
:=\max_{\min\{i,j\}<q\le\max\{i,j\}}e_{q,R},
\end{equation}
and put
\begin{equation}
d_K(w_{i,R},w_{i,R}):=0.
\end{equation}
For vertices in different branches put
\begin{equation}\label{eq:NA-dK-diff}
d_K(w_{i,R},w_{j,S}):=\max\{d_K(0,w_{i,R}),d_K(0,w_{j,S})\}.
\end{equation}
Index the coordinates of \(E\) by the edges of \(K\).  For \(x\in K\), define
\(\Phi(x)\in E\) by placing \(2^{-q}\) on each edge of length \(2^q\) of the path
from \(0\) to \(x\), placing \(1\) on each outer unit edge, and \(0\) on all
other coordinates.  Let \(U\) be the union of the balls \(B(\Phi(k),1/4)\), and
define
\begin{equation}\label{eq:NA-rho}
\rho(f):=
\begin{cases}
\Phi(k),&f\in B(\Phi(k),1/4)\text{ for some }k\in K,\\
\Phi(0),&f\notin U.
\end{cases}
\end{equation}
Let \(\sigma:K\to K\) be the shift
\begin{equation}\label{eq:NA-shift}
\sigma(w_{j,R})=w_{j-1,R}\quad(j\ge1),\qquad \sigma(0)=0,
\end{equation}
identify \(K\) with \(\Phi(K)\), and set
\begin{equation}\label{eq:NA-T}
T:=\sigma\circ\rho.
\end{equation}
For \(x=w_{j,R}\) write
\begin{equation}
h(x):=j,\qquad h(0):=0.
\end{equation}
Then \(T:E\to E\) is
continuous and \(T\in\mathcal C_2\setminus\mathcal C_1\).

The set \(K\) is discrete and complete, and \(\sigma\) is continuous.  Since
\(|2^{-q}|_2=2^q\) and \(|1|_2=1\),
\begin{equation}
\|\Phi(x)-\Phi(y)\|_\infty=d_K(x,y).
\end{equation}
Thus \(\Phi\) preserves distances, the
balls \(B(\Phi(k),1/4)\) are pairwise disjoint and clopen, and \(\rho\) is a
continuous retraction.  In particular, \(T\) is continuous.

We first verify that \(\sigma\in\mathcal C_2\).  Let
\(u,v\in K\) satisfy
\begin{equation}
U_{\sigma}^{(2)}(u,v)\le t.
\end{equation}
If \(u=v\), the estimate is
trivial, so assume \(u\ne v\).  If \(h(u)=0\), the bound for \(h(u)\) is
trivial.  If \(1\le h(u)=j\le R\), then
\begin{equation}
U_{\sigma}^{(2)}(u,v)\ge d_K(u,\sigma u)=2^j,
\end{equation}
so \(j\le\log_2 t\).  If \(h(u)=R+1\), then \(u=w_{R+1,R}\).  For \(v\ne u\)
the following alternatives hold:
\begin{equation}
\begin{cases}
h(v)\le R-1\text{ or }v\text{ lies in another branch}:&d(u,v)\ge2^R,\\
h(v)=R:&d(\sigma u,\sigma v)=2^R,\\
h(v)=R+2:&d(\sigma^2u,\sigma^2v)=2^R.
\end{cases}
\end{equation}
The remaining case \(h(v)=R+1\) gives \(v=u\), which is excluded.  Hence
\begin{equation}
U_{\sigma}^{(2)}(u,v)\ge2^R.
\end{equation}
Thus \(R\le\log_2 t\) and \(h(u)\le\log_2 t+1\).  If \(h(u)=R+2\), then
\(\sigma^2u=w_{R,R}\).  The only points of \(K\) at distance less than
\(2^R\) from \(w_{R,R}\) are \(w_{R+1,R}\) and \(w_{R+2,R}\).  Since
\(\sigma^2v\) has height at most \(R\), it is neither of these; and
\(\sigma^2v\ne w_{R,R}\), because \(\sigma^2v=w_{R,R}\) would force
\(v=w_{R+2,R}=u\), contrary to \(u\ne v\).  Hence
\begin{equation}
d_K(\sigma^2u,\sigma^2v)\ge2^R,\qquad
U_{\sigma}^{(2)}(u,v)\ge2^R.
\end{equation}
Thus \(R\le\log_2 t\) and \(h(u)\le\log_2 t+2\).  The same case analysis,
with \(v\) in place of \(u\), gives the same bound for \(h(v)\).  For \(t<1\),
neither \(u\) nor \(v\) can be non-root, because \(U_{\sigma}^{(2)}(u,v)\)
contains the increments \(d_K(u,\sigma u)\) and \(d_K(v,\sigma v)\), each of
which is at least \(1\) when the corresponding point is non-root.  We may
therefore assume \(t\ge1\) and take
\begin{equation}
N(t):=\max\{3,\lfloor\log_2 t\rfloor+4\}
\end{equation}
and define a new sequence \((\varphi_n)\) by
\begin{equation}
\varphi_n(0):=0,\qquad
\varphi_n(t):=
\begin{cases}
16t,&t>0,\ n\le N(t),\\
0,&t>0,\ n>N(t).
\end{cases}
\end{equation}
Each \(\varphi_n\) is nondecreasing and bounded on every bounded interval, and
\begin{equation}
\varphi_0(t)=16t\ge t\qquad(t>0).
\end{equation}
Since \(N(t)\) is bounded on bounded intervals of \(t\), for every bounded
interval \([0,T]\) we have \(\varphi_n(t)=0\) for all \(0\le t\le T\) once
\(n>N(T)\).  Thus \(\varphi_n\to0\) uniformly on every bounded interval.
Since
\begin{equation}
h(u),h(v)\le\log_2 t+2\le N(t),
\end{equation}
if \(n>N(t)\), then
\begin{equation}
\sigma^nu=\sigma^nv=0.
\end{equation}
If \(n\le N(t)\), then, by
Lemma~\ref{lem:basic}(ii),
\begin{equation}
L_{\sigma}^{(2)}(\sigma^nu,\sigma^nv)
\le d_K(\sigma^{n+1}u,\sigma^{n+1}v)
\le 2^{N(t)}\le 16t.
\end{equation}
Thus \(\sigma\in\mathcal C_2\).

To verify that \(T\in\mathcal C_2\), let \(f,g\in E\).
If \(\rho f=\rho g\), then \(Tf=Tg\), and
\begin{equation}
P_T^{(2)}(f,g)=0,\qquad L_T^{(2)}(f,g)=L_T(f,g)=d(Tf,Tg)=0,
\end{equation}
so the condition for \(T\in\mathcal C_2\) is trivial.  Suppose
now that \(k:=\rho f\) and \(\ell:=\rho g\) are distinct points of \(\Phi(K)\).
For \(w\in\Phi(K)\) with \(w\ne k\), we have \(d(k,w)\ge1\) and
\(d(f,k)\le1/4\), so the ultrametric inequality gives \(d(f,w)=d(k,w)\).
Thus
\begin{equation}\label{eq:retraction-distance}
d(f,w)=d(k,w)\quad(w\ne k),\qquad d(f,k)\le \frac14.
\end{equation}
Since
\begin{equation}
d(f,k)\le1/4<1\le d(k,\ell),\qquad
d(g,\ell)\le1/4<d(k,\ell)=d(f,\ell),
\end{equation}
the ultrametric inequality gives
\begin{equation}
d(f,\ell)=d(k,\ell),\qquad
d(f,g)=d(f,\ell)=d(k,\ell).
\end{equation}
Moreover,
\begin{equation}
Tf=\sigma k,\qquad Tg=\sigma\ell,\qquad
T^2f=\sigma^2k,\qquad T^2g=\sigma^2\ell.
\end{equation}
Hence
\begin{equation}
\begin{aligned}
U_T^{(2)}(f,g)=\max\{&d(f,g),d(Tf,Tg),d(T^2f,T^2g),\\
&d(f,Tf),d(g,Tg),d(Tf,T^2f),d(Tg,T^2g)\}.
\end{aligned}
\end{equation}
Every term in this maximum is at least the corresponding term in
\(U_{\sigma}^{(2)}(k,\ell)\).  Indeed, the first three terms are equal.  For
the fourth term,
\begin{equation}
d(f,Tf)=
\begin{cases}
d(k,\sigma k),&\sigma k\ne k,\\
d(f,k)\ge0=d(k,\sigma k),&\sigma k=k.
\end{cases}
\end{equation}
The same argument applies to \(g\); and the last two terms are equal.
Therefore
\begin{equation}\label{eq:retraction-U}
U_T^{(2)}(f,g)\ge U_{\sigma}^{(2)}(k,\ell).
\end{equation}
For the lower quantity, once an orbit has entered the tree we have
\begin{equation}
T^nf=\sigma^nk,\qquad T^ng=\sigma^n\ell\quad(n\ge1),
\end{equation}
so the two
lower quantities agree at all positive shifts.  At shift \(n=0\),
\begin{equation}
L_T^{(2)}(f,g)\le d(Tf,Tg)\le U_T^{(2)}(f,g).
\end{equation}
Since
\begin{equation}
\varphi_0(t)=16t\ge t\qquad(t>0),
\end{equation}
we have
\begin{equation}
L_T^{(2)}(f,g)\le\varphi_0(U_T^{(2)}(f,g)).
\end{equation}
For \(n\ge1\), \(T^nf=\sigma^nk\) and \(T^ng=\sigma^n\ell\), so
\begin{equation}
\begin{aligned}
L_T^{(2)}(T^nf,T^ng)
&=L_{\sigma}^{(2)}(\sigma^nk,\sigma^n\ell)\\
&\le \varphi_n\bigl(U_{\sigma}^{(2)}(k,\ell)\bigr)
\le \varphi_n\bigl(U_T^{(2)}(f,g)\bigr).
\end{aligned}
\end{equation}
Together with the estimate at \(n=0\), this gives \(T\in\mathcal C_2\).
Finally, put \(x_R:=w_{R+1,R}\) and \(y_R:=w_{R+2,R}\).  Since
\(T=\sigma\) on \(K\), the pair \(x_R,y_R\), its image, and the two increments
are outer edges of length \(1\), so \(U_T(x_R,y_R)=1\).  Moreover,
\(Tx_R=w_{R,R}\), \(Ty_R=w_{R+1,R}\), and \(T^2y_R=w_{R,R}=Tx_R\), so the
fallback formula gives
\begin{equation}
L_T(Tx_R,Ty_R)=d(T^2x_R,T^2y_R)=d(w_{R-1,R},w_{R,R})=2^R.
\end{equation}
If
\(T\in\mathcal C_1\), then \(2^R\le\psi_1(1)\) for every \(R\ge1\), a
contradiction.  Hence \(T\notin\mathcal C_1\).  Thus
\(T\in\mathcal C_2\setminus\mathcal C_1\).
\end{example}

\section{Conclusion}\label{sec:conclusion}

We have introduced a variable-window version of the relaxed asymptotic
contraction condition of Shi \cite{Shi2026}.  The window length may depend on
the pair of points, subject to local boundedness with respect to the metric.
Theorem~\ref{thm:main} shows that the fixed point conclusion of the asymptotic
contraction theory holds in this setting, provided \(T\) has a bounded orbit.
The proof proceeds by monotone majorants, reduction to a fixed window on a
bounded orbit, and a local estimate along a single orbit.

The construction in Section~\ref{sec:strict} shows that the variable-window
class is strictly larger than the union of all fixed-window classes.  The
window function in that construction grows with the component index, and the
distance from the root is at least the component index, so the construction
respects the required local boundedness of \(\kappa\).  Sharp estimates for
the minimal window length in terms of the distance between the points remain
open, as does the replacement of local boundedness by a condition on orbits.

Finally, the first strict inclusion \(\mathcal C_1\subsetneq\mathcal C_2\) is
already visible in a single component of the tree.  This example is realized
on a closed subset of \(\ell^1\), and a single-component ultrametric
version of the construction is realized on the whole space of a
non-Archimedean Banach space.

\section*{Declarations}

\noindent\textbf{Funding.}
This work was supported by the 2025 Joint Social Science Research Project of
the Research Center of Hubei Micro and Small Enterprises Development, School
of Economics and Management, Hubei Engineering University, and the Xiaogan
Federation of Social Sciences (No.~LH202507).

\noindent\textbf{Competing interests.}
The author declares no competing interests.

\noindent\textbf{Ethics approval and consent to participate.}
Not applicable.

\noindent\textbf{Consent for publication.}
Not applicable.

\noindent\textbf{Data availability.}
Data sharing is not applicable to this article as no datasets were generated
or analyzed.

\noindent\textbf{Code availability.}
Not applicable.

\noindent\textbf{Authors' contributions.}
The author is the sole contributor to the conception and design of the study,
the proofs, the construction of the examples, and the writing of the
manuscript.

\noindent\textbf{Acknowledgements.}
Not applicable.

\noindent\textbf{Use of AI.}
During the preparation of this work, the author used an AI-assisted language
model (DeepSeek) solely for language polishing.

\end{document}